\documentclass[a4paper,twoside,12pt]{amsart}
\usepackage{amsthm, amsmath, amssymb}
\usepackage[margin=4cm]{geometry} 
\usepackage{xy} \xyoption{all}
\RequirePackage{mathrsfs}
\DeclareMathAlphabet{\othercal}{U}{eus}{m}{n}
\usepackage{color}

\newenvironment{red}
{\relax\color{red}}
{\hspace*{.3ex}\relax}
\newcommand{\ber}{\begin{red}}
\newcommand{\er}{\end{red}}

\usepackage{Stack_cosheaves}

\title{On the stack of cosheaves of modules}

\author[P. Polesello]{Pietro Polesello} 

\address{Dipartimento di Matematica\\ 
Universit\`a di Padova\\ 
via Trieste 63\\
35121 Padova, Italy}

\email{pietro@math.unipd.it}

\author[L. Prelli]{Luca Prelli} 

\address{Dipartimento di Matematica\\ 
Universit\`a di Padova\\ 
via Trieste 63\\
35121 Padova, Italy}

\email{lprelli@math.unipd.it}

\begin{document}

\date{}


\maketitle

%
%

\begin{abstract} 
In this paper we study the pair of functors
$$
\xymatrix{\stkMod(R_X) & \stkCoSh(R_X) \ar[l] \ar[r]  & \stkFun[R](\stkMod(R_X),\catMod(R))}
$$
from the stack of cosheaves of $R$-modules on a topological space $X$ to the stack of sheaves of $R$-modules (on the left-hand side) and to that of $R$-linear functors from $\stkMod (R_X)$ to the category of $R$-modules (on the right-hand side). In particular, we show that through these functors the substack of flabby cosheaves of $k$-vector spaces on a locally compact space (for a field $k$) is equivalent both to the substack of c-soft sheaves and to the substack of $k$-linear exact right-continuous functors.
\end{abstract}

\section*{Introduction}
Let $X$ be a topological space and $R$ a commutative ring. Given a cosheaf of $R$-modules $C$ on $X$, one may naturally associate to it 
the tensor product $R$-module $F\otimes_R C$ with respect to a sheaf of $R$-modules $F$, and the sheaf of $R$-modules $\lambda C$, whose sections on an open subset $U$ are the globally defined cosections of $C$ supported on $U$. 
As an example, consider the cosheaf $C$ which is equal to $R$ on any open subset of $X$ that contains the point $x\in X$ and $0$ otherwise. Then 
$F\otimes_R C$ is the stalk of $F$ at $x$ and $\lambda C$ is the skyscraper sheaf with stalk $R$ at $x$.

These constructions define a pair of functors from the stack 
$\stkCoSh(R_X)$ of cosheaves of $R$-modules on $X$. Precisely, the assignments $C \mapsto \lambda C$ and $C \mapsto \cdot\otimes_R C$ define the functors of stacks
\begin{equation}\label{eq:intro}
\xymatrix{\stkMod(R_X) & \stkCoSh(R_X) \ar[l]_-{\lambda} \ar[r]^-{\cdot\otimes_R (\,)}   & \stkFun[R](\stkMod(R_X),\catMod(R))}
\end{equation}
where $\stkMod (R_X)$ denotes the stack of sheaves of $R$-modules on $X$ and 
$\stkFun[R](\stkMod(R_X),\catMod(R))$ that of $R$-linear functors from $\stkMod (R_X)$ to the category of $R$-modules.

In this paper, we first prove that $\lambda$ in~\eqref{eq:intro} defines an equivalence of stacks when restricted to flabby cosheaves and $c$-soft sheaves on a locally compact space $X$ (Theorem~\ref{th:c-soft}). Following Bredon~\cite[Chap. V]{Bre97}, we show that the functor $\sect_c$ of sections with compact support defines a quasi-inverse of $\lambda$. Our definition of the functor $\lambda$, when restricted to flabby cosheaves, is compatible with Bredon's construction, but since it avoids the use of the notion of support of cosections, it extends to cosheaves with values in categories not necessarily of $R$-modules (\emph{e.g.} abelian categories satisfying~\cite[(17.4.1)]{KS06}).

Second, we prove an Eilenberg-Watts theorem over $X$ (Theorem~\ref{th:LawR}), establishing that $\cdot\otimes_R (\,)$ in~\eqref{eq:intro} defines an equivalence between the stack $\stkCoSh(\sha_X)$ of $\sha$-valued cosheaves on $X$ (for a cocomplete abelian category $\sha$ such that filtrant inductive limits are exact) and the substack of $\stkFun[R](\stkMod(R_X),\sha)$ of right-continuous functors, which restricts to an equivalence between flabby cosheaves and exact functors when $R=k$ is a field. In particular, if $X$ is locally compact and 
$\sha=\catMod (k)$, the functors in~\eqref{eq:intro} restrict to an equivalence of stacks
\begin{equation}\label{eq:intro2}
\stkMod[{c-\mathrm{soft}}](k_X)\approx \stkFun[k]^{rc, ex}(\stkMod (k_X),\catMod (k))
\end{equation}
thus realizing the stack $\stkMod[{c-\mathrm{soft}}](k_X)$ of $c$-soft sheaves of $k$-modules as a "dual" of the stack $\stkMod (k_X)$ of sheaves of $k$-modules.

While Theorem~\ref{th:LawR} reduces to (a version of) the Eilenberg-Watts theorem when $X=\{pt\}$, for a non-trivial topological space $X$ it encodes functors of geometrical nature, such as the "stalk at $x$" functor for $x\in X$, or functors associated to singular homology or to compact support cohomology (cf. Example~\ref{ex:LawR}).  Moreover, by choosing $\sha = \catMod (R_Y)$, the category of sheaves of $R$-modules on $Y$, one may also consider integral transform type functors $\catMod (R_X) \to \catMod (R_Y)$ (cf. Remark~\ref{rk:EW} (ii)).

Finally, let us note that results analogous to Theorem~\ref{th:LawR} over the subanalytic site of a real analytic manifold $X$ were used in~\cite{KS96} to define the Whitney functor $\cdot \wtens \shc_X^\infty$, a fundamental tool in Algebraic and Microlocal Analysis. We refer to~\cite{KS01} for related results over sites with $\sht$-topologies and to~\cite{PP25} for an account on subanalytic cosheaves.

\smallskip

Despite that they appear naturally in many mathematical contexts ({\it e.g.} they are the natural coefficients spaces for homology theories), cosheaves occur quite rarely in literature, mainly because the notion of cosheaf is dual to that of sheaf, but behaves worse with respect to operations such as "forgetting the structure" or "(co)sheafification". In Bredon's book~\cite{Bre97}, the classical reference for cosheaves of abelian groups, some of these difficulties are overcome by restricting to the class of "smooth" cosheaves. An other option is to enlarge the target category to that of pro-objects, an idea used in~\cite{Sch87} (see also~\cite{Su01}) for cosheaves of abelian groups, and more recently by Prasolov~\cite{Pra16} for cosheaves with values in any cocomplete category. However, in this paper we do not need a "cosheafification" functor and we will consider neither "smooth" cosheaves, nor cosheaves with values in categories of pro-objects. 



\medskip

This paper is organized as follows. In Section~\ref{se:Cosh} we review the basic notions of the stack of cosheaves with values in a cocomplete category; in Section~\ref{se:AbCosh} we restrict to cosheaves of $R$-modules (for a commutative ring $R$) and we focus on the functor $\lambda$ from (pre-)cosheaves to sheaves, which defines an equivalence between the stack of flabby cosheaves and that of $c$-soft sheaves on a locally compact space $X$ (Theorem~\ref{th:c-soft}); in Section~\ref{se:Proof} we give the proof of Theorem~\ref{th:c-soft}, by showing that the functor $\sect_c$ of sections with compact support provides a quasi-inverse of $\lambda$; in Section~\ref{se:Law} we prove an Eilenberg-Watts theorem over $X$ (Theorem~\ref{th:LawR}), stating that the stack $\stkCoSh(\sha_X)$ of cosheaves with values in a cocomplete $R$-linear abelian category $\sha$ is equivalent to the stack of $R$-linear right-continuous functors from the stack $\stkMod (R_X)$ of sheaves of $R$-modules to $\sha$; moreover, when $R=k$ is a field, we prove that flabby cosheaves correspond to exact right-continuous functors. We then deduce the equivalence~\eqref{eq:intro2} (Corollary~\ref{cor:dual}).

\medskip

\subsection*{Notations and Conventions} In this text, when dealing with categories and stacks, we will not mention any smallness condition (with respect to a given universe), leaving to the reader the task to make it precise when necessary.

For categories $\shc$ and $\shd$, we denote by $\catFun(\shc,\shd)$ the category of functors $\shc\to\shd$ and natural morphisms between them; for a topological space $X$, we use the notation $V \Subset U$ to denote a relatively compact subset of $U\subset X$.

\medskip

\noindent
{\bf Acknowledgement}
Research partly supported by grant 2024DM1DOR-00338, Padova University. The second author is partially supported by Gruppo Nazionale per l'Analisi Matematica, la Probabilit\`a e le loro Applicazioni (GNAMPA) of Istituto Nazionale di Alta Matematica (INdAM). We would like to thank Luisa Fiorot for useful discussions.

\section{Cosheaves with values in a cocomplete category}\label{se:Cosh}

In this section, $\shc$ denotes a cocomplete category, \emph{i.e.} a category which admits all small inductive limits (\emph{e.g.} $\shc=\Set$, the category of sets, or $\shc=\catMod (R)$, the category of $R$-modules for a ring $R$).

Let $X$ be a topological space and denote by $\catOp(X)$ the category of its  open subsets with inclusion morphisms. Note that, for any open cover $\{U_i\}_{i\in I}$, we have $\ilim[i \in I]  U_i = \union_{i\in I} U_i$ in $\catOp(X)$.

\begin{definition}\label{def:cosheaf}
\begin{itemize}
\item[(i)]
A $\shc$-valued pre-cosheaf on $X$ is a functor
$$
C \colon \catOp(X) \to  \shc.
$$
For an open inclusion $U \subset V$, the associated \emph{extension} morphism in $\shc$ will be denoted by 
$$
e_{U,V} \colon C(U) \to C (V).
$$
A morphism between pre-cosheaves is a morphism of functors, and we set 
$$
\catPCoSh(\shc_X)=\catFun(\catOp(X),\shc)
$$
the category of $\shc$-valued pre-cosheaves on $X$.

\item[(ii)]
A $\shc$-valued pre-cosheaf $C$ is called a cosheaf (resp., a separated pre-cosheaf) if for any open cover 
$\{U_i\}_{i\in I}$ stable by finite intersections\footnote{Note that, given an open cover $\{U_i\}_{i\in I}$ one may always find an open cover stable by finite intersections which is cofinal to $\{U_i\}_{i\in I}$ by adding all finite intersections.} the natural morphism in $\shc$
\begin{equation}\label{eq:cosheaf}
\ilim[i \in I]  C(U_i) \to C(\union_{i\in I} U_i) 
\end{equation}
is an isomorphism (resp., an epimorphism\footnote{Recall that a morphism $f\colon P\to Q$ in $\shc$ is an epimorphism if for any pair of parallell morphisms $g_1,g_2\colon Q \rightrightarrows R$, $g_1\circ f = g_2\circ f$ implies $g_1= g_2$.}).
The full subcategory of $\catPCoSh(\shc_X)$ whose objects are cosheaves will be denoted by
$\catCoSh(\shc_X)$.

\item[(iii)]
A $\shc$-valued pre-cosheaf (resp., a cosheaf) $C$ is flabby if the extension morphism $e_{UX}\colon C(U) \to C (X)$ is a monomorphism\footnote{Recall that a morphism $f\colon P\to Q$ in $\shc$ is a monomorphism if it is an epimorphism in $\shc^\op$. 
} for any open subset $U\subset X$ (equivalently, if $e_{UV}\colon C(U) \to C (V)$ is a monomorphism for any open inclusion $U\subset V$).
\end{itemize}
\end{definition}
Note that, since the empty set $\emptyset$ is an initial object in $\catOp(X)$, then $C(\emptyset)$ is an initial object in $\shc$ for any $\shc$-valued cosheaf $C$. In particular, for $X=\{pt\}$, the assignment $C\mapsto C(\{pt\})$ defines an equivalence of categories $\catCoSh(\shc_{\{pt\}})\approx \shc$.

Let $\DUnion$ denote the coproduct in $\shc$. Then the cosheaf condition (ii) means that 
for any open subset $U\subset X$ and any open cover $\{U_i\}_{i\in I}$ of $U$, the natural sequence given by the extension morphisms
$$
\xymatrix{\DUnion_{(i,j)\in I^2} C(U_{ij}) \ar@<.2pc>[r]^-{e_1} \ar@<-.2pc>[r]_-{e_2}  & \DUnion_{i\in I} C(U_i)  \ar[r] & C(U)}
$$
is a coequalizer (here, and in the sequel, $U_{ij} = U_i \cap U_j$ and $e_1$, resp. $e_2$, is obtained by using the extensions $e_{U_{ij},U_i}$, resp. $e_{U_{ij},U_j}$).

\begin{lemma}\label{le:cosh}
Let $C$ be a $\shc$-valued pre-cosheaf. Then $C$ is a cosheaf if and only if
\begin{itemize}
\item[(i)] 
the morphism~\eqref{eq:cosheaf} is an isomorphism for any open cover stable by finite unions; 

\item[(ii)] 
for any pair of open subsets $U,V\subset X$, the commutative diagram given by the extension morphisms
\begin{equation}\label{eq:cocart-cosheaf}
\xymatrix{ 
     C(U\cap V)  \ar[r]^-{e_{U\cap V,U}} \ar[d]_-{e_{U\cap V,V}} & 
     C(U) \ar[d]^-{e_{U,U\cup V}} \\
     C(V)  \ar[r]^-{e_{V,U\cup V}} & C(U\cup V)}
\end{equation}
is cocartesian.

\end{itemize}
\end{lemma}

\begin{proof}
Recall that the diagram~\eqref{eq:cocart-cosheaf} is cocartesian if and only if the associated sequence
$$
\xymatrix{ C(U\cap V) \ar@<.2pc>[r] \ar@<-.2pc>[r]  &C(U)\dunion C(V) \ar[r] & C(U\cup V)}
$$
is a coequalizer, hence we have only to prove that (i) and (ii) imply the cosheaf condition in Definition~\ref{def:cosheaf} (ii). By a standard result on inductive limits (see for example~\cite[Lemma 3.2.8]{KS06}), for any open cover $\{U_i\}_{i\in I}$ stable by finite intersections one has 
$$
\ilim[i \in I]  C(U_i) \simeq \ilim[J\subset I  \atop J \text{ finite}]  \left(\ilim[i \in J]  C(U_i) \right)
$$
where the finite subsets $J\subset I$ are such that $\{U_i\}_{i\in J}$ is stable by finite intersections. 
As the set of finite subsets of $I$, ordered by inclusion, is stable by finite unions, it follows that $C$ is a cosheaf whenever~\eqref{eq:cosheaf} is an isomorphism for any open cover stable by finite unions ({\it i.e.} (i)) and for any finite open cover stable by finite intersections. The latter is equivalent to (ii), since by induction we may reduce to finite open covers of the form $\{U,V, U\cap V\}$.
\end{proof}


\begin{remark}\label{rk:for}
Unlike sheaves, cosheaves are not preserved by forgetful functors (\emph{e.g.} "underlying set" functor), since in general these do not commute with all small inductive limits. However, if a forgetful functor admits a left adjoint (\emph{e.g.} a "free construction" functor), the latter commutes with small inductive limits, hence it preserves cosheaves. 

As an example, a cosheaf of (abelian) groups does not define an underlying cosheaf of sets (since direct sums of (abelian) groups do not coincide with disjoint unions of the underlying sets), but the pre-cosheaf of (abelian) groups freely generated by a cosheaf of sets is a cosheaf.
\end{remark}

\begin{example}\label{ex:cosh}
On $X$ there are natural $\Set$-valued (pre-)cosheaves. To an open subset $U\subset X$,  the trivial pre-cosheaf $t_X$ assigns the set $U$; the terminal pre-cosheaf the terminal set $pt$; the initial pre-cosheaf $\emptyset^X$ the initial set $\emptyset$ and the connected  components (resp., $0$-th homotopy) pre-cosheaf $\#_X$ (resp., $\pi_{0,X}$) the set $\#U$ (resp., $\pi_{0}(U)$) of connected (resp., path-connected) components of $U$. 

Clearly, $t_X$ and $\emptyset^X$ are cosheaves, and one easily checks (for example, by using Lemma~\ref{le:cosh}) that $\pi_{0,X}$ is a cosheaf as well. 
By contrast, $\#_X$ in general is only a separated pre-cosheaf\footnote{Note that, however, $\#_X$ always defines a cosheaf with values in the category of topological spaces, where, for an open subset $U\subset X$, one considers on $\#U$ the quotient topology.} (it does not satisfy Lemma~\ref{le:cosh} (ii) for $X$ the deleted comb space), and it is a cosheaf whenever $X$ is totally disconnected (as the natural epimorphism $t_X \to \#_X$ is an isomorphism) or locally connected (as $\#_X$ is the restriction to 
$\catOp(X)$ of the connected component functor from locally connected topological spaces to $\Set$, which is a left adjoint to the discrete topology functor, so that it commutes with small inductive limits).

Similarly, there are natural (pre-)cosheaves with values in the category $\catAb$ of abelian groups, such as the $0$-th singular homology pre-cosheaf $H_{0,X}$, which assigns to $U$ the group of singular $0$-th homology of $U$ (this is in fact a cosheaf by Remark~\ref{rk:for}, since $H_{0,X}(U)\simeq\Z[\pi_{0,X}(U)]$, the free abelian group generated by $\pi_{0,X}(U)$), and the pre-cosheaf $\shc_{X,c}$ of continuous complex-valued functions with compact support, with the \emph{extension by zero} morphisms (this is a flabby cosheaf when $X$ is locally compact, see Example~\ref{ex:cont}.).
\end{example}

\medskip

If $U\subset X$ is an open subset and $C$ is a $\shc$-valued cosheaf on $X$, then its restriction $C|_{U}$ is a cosheaf on $U$. Hence one defines the pre-stack 
$\stkCoSh(\shc_X)$ on $X$ of $\shc$-valued cosheaves by
$$
X\supset U\mapsto \catCoSh(\shc_U).
$$
Recall that a (pre-)stack $\shs$ on $X$ is cocomplete if the opposite (pre-)stack 
$\shs^\op$ is complete; this means that for each open subset $U\subset X$ the category $\shs(U)$ is cocomplete and for each open inclusion $U\subset V$ the restriction functor $\rho_{UV}\colon \shs(U)\to \shs(V)$ is right-continuous (\emph{i.e.} commutes with small inductive limits).
\begin{proposition}
$\stkCoSh(\shc_X)$ is a cocomplete stack.
\end{proposition}

\begin{proof}
By definition, a $\shc$-valued pre-cosheaf $C$ defines a pre-sheaf  $C^\op$ with values in the complete category $\shc^\op$, and this is a sheaf (resp., a separated pre-sheaf) if and only if $C$ is a cosheaf (resp., a separated pre-cosheaf). Hence the pre-stack $\stkCoSh(\shc_X)$ is equivalent to $\catop{\stkSh(\catop{\shc}_X)}$, the opposite of the pre-stack on $X$ of 
$\shc^\op$-valued\footnote{Note that in general 
$\shc$ is not equivalent to $\catop{\shc}$ (\emph{e.g.} $\Set^\op$ is equivalent to the category of complete atomic Boolean algebras by the Lindenbaum-Tarski duality).}  sheaves. Since $\stkSh(\catop{\shc}_X)$ is a complete stack, the result follows.
\end{proof}
In particular, one can glue cosheaves defined by descent data. Moreover, given $\shc$-valued cosheaf $C$ and pre-cosheaf $D$, the pre-sheaf of sets 
$\hom[\catPCoSh(\shc_X)](C,D)$ defined by 
$$ 
X\supset U\mapsto  \sect(U;\hom[\catPCoSh(\shc_X)](C,D)) = 
\Hom[\catPCoSh(\shc_U)](C|_U,D|_U)
$$
is a sheaf. Note that, for each $T\in\Ob{\shc}$ we have a natural bijection
$$
\Hom[\catPCoSh(\shc_U)](C|_U,T|_U)\simeq \Hom[\shc](C(U),T),
$$
where we still denote by $T$ the constant pre-cosheaf $X\supset U \mapsto T$.

\begin{definition}
For a $\shc$-valued pre-cosheaf $C$ and $T\in\Ob{\shc}$, the $T$-dual of $C$, denoted by $\Hom[\shc](C,T)$, is the pre-sheaf of sets $\hom[\catPCoSh(\shc_X)](C,T)$, {\it i.e.} the pre-sheaf
$$
X\supset U\mapsto \Hom[\shc](C(U),T). 
$$
\end{definition}

\begin{lemma}\label{le:1}
Let $C$ be a $\shc$-valued pre-cosheaf on $X$. Then $C$ is a cosheaf (resp. a separated pre-cosheaf) if and only if for any $T\in\Ob{\shc}$ the $T$-dual pre-sheaf $\Hom[\shc](C,T)$ is a sheaf (resp. a separated pre-sheaf).
\end{lemma}

\begin{proof}
Since the (contravariant) functor $\Hom[\shc](\, \cdot \, ,T)$ commutes with small inductive limits, the result follows immediately by Yoneda's Lemma and from the fact that a morphism $f\colon P \to Q$ in $\shc$ is an epimorphism if and only if $\cdot \circ f \colon \Hom[\shc](Q,T) \to \Hom[\shc](P,T)$ is injective for any $T\in\Ob{\shc}$.
\end{proof}

It follows that for each $T\in\Ob{\shc}$ we get a functor of stacks
\begin{equation}\label{eq:T-dual}
\Hom[\shc](\, \cdot\,,T) \colon \stkCoSh(\shc_X) \to \catop{\stkSh}_X
\end{equation}
where $\stkSh_X$ denotes the stack of sheaves of sets on $X$. 

\begin{example}\label{ex:dual}
Some classical sheaves arise as dual of cosheaves, such as the sheaf of $T$-valued functions, for a set $T$, which is the $T$-dual of the trivial cosheaf $t_X$, or 
the skyscraper sheaf with stalk $T$ at $x\in X$, which is the $T$-dual of the cosheaf 
$\delta_x \colon X\supset U \mapsto \{x\}\cap U$.
\end{example}

\section{Cosheaves of $R$-modules}\label{se:AbCosh}

Let $R$ be a commutative ring.
In this and next Sections, all (pre-)cosheaves and (pre-)sheaves on $X$ are of $R$-modules, \emph{i.e.} with values in the category 
$\catMod (R)$ of $R$-modules\footnote{The results of Sections~\ref{se:AbCosh} and~\ref{se:Proof} remain true if one replaces $\catMod (R)$ by an abelian category satisfying~\cite[(17.4.1)]{KS06}.}. We denote by $\catMod(R_X)$ (resp., $\catCoSh(R_X)$) the category of sheaves (resp., cosheaves) of $R$-modules on $X$ and by 
$\stkMod(R_X)$ (resp., $\stkCoSh(R_X)$) the associated stack on $X$.

Recall that the monomorphisms (resp. epimorphisms) in $\catMod (R)$ are the injective (resp. surjective) morphisms, and that a pre-cosheaf $C$ of $R$-modules on $X$ is a cosheaf if for any open subset $U\subset X$ and any open cover $\{U_i\}_{i\in I}$ of $U$, the sequence of $R$-modules
$$
\xymatrix{\DSum_{(i,j)\in I^2} C(U_{ij}) \ar[r]^{\delta}  & \DSum_{i\in I} C(U_i)  \ar[r]^{\epsilon} & C(U)  \ar[r] & 0}
$$
is exact, where we set $\delta = e_1-e_2 = \Sigma_{(i,j)\in I^2} (e_{U_{ij}, U_i} - e_{U_{ij}, U_j})$ and $\epsilon = \Sigma_{i\in I} e_{U_i, U}$. 
In particular, if $C$ is a flabby cosheaf, the diagram~\eqref{eq:cocart-cosheaf} is cocartesian and cartesian, and it is equivalent to the Mayer-Vietoris exact sequence
\begin{equation}\label{eq:MV-cosheaf}
0 \to C(U \cap V) \to[\delta]  C(U)\oplus C(V) \to[\epsilon] C(U \cup V) \to 0.
\end{equation}

Note that, for an $R$-module $L$, the $L$-dual functor~\eqref{eq:T-dual} factors through
\begin{equation}\label{eq:T-dualR}
\Hom[\catMod (R)](\, \cdot\,,L) \colon \stkCoSh(R_X) \to\catop{\stkMod (R_X)}.
\end{equation}

\begin{example}\label{ex:A-dual}
The $L$-dual of the $0$-th singular homology cosheaf $H_{0,R_X} = R\tens_\Z H_{0,X}$ is isomorphic to the $0$-th singular cohomology sheaf $H^0(\ \cdot \ ; L)$ (which is the constant sheaf with stalk $L$, if $X$ is locally path-connected). If $X$ is an $n$-dimensional topological manifold, the orientation sheaf $or_X$ is the $R$-dual of the cosheaf 
$H_c^n(\ \cdot \ ;R)\colon X\supset U \mapsto H_c^n(U;R)$.
\end{example}

Let us define a functor of stacks
\begin{equation}\label{eq:lambda}
\lambda \colon \stkCoSh(R_X) \to \stkMod(R_X).
\end{equation}

Let $C$ be a pre-cosheaf on $X$. For a closed subset $S\subset X$, we define the pre-cosheaf $C_S$
$$
X \supset V \mapsto C_S(V) = \plim[{V \supset} W \supset S \cap V] C(W)
$$ 
(here $W$ runs over open subsets of $X$). Note that $C_\emptyset \simeq 0$, $C_X \simeq C$ and for closed subsets $S_1 \subset S_2\subset X$ there is a natural morphism of pre-cosheaves $C_{S_1} \to C_{S_2}$, which is a monomorphism if $C$ is flabby. Moreover, for a flabby pre-cosheaf $C$, we have 
$$
C_S(V)=\bigcap_{{V \supset} W \supset S \cap V}C(W)
$$
as a submodule of $C(X)$.

For an open subset $U\subset X$, we define the pre-cosheaf $C_U$ on $X$ as the co-kernel of the morphism of pre-cosheaves $C_{X \setminus U} \to C$, {\it i.e.}
$$
X \supset V \mapsto C_U(V) =\coker\left( \plim[W \supset V \setminus U]C(W) \to C (V)\right).
$$

For open subsets $U_1 \subset U_2\subset X$ there is a commutative diagram with exact rows
$$
\xymatrix{
C_{X \setminus U_2}(X) \ar[d] \ar[r] & C(X) \ar@{=}[d] \ar[r] & C_{U_2}(X) \ar[d]  \ar[r]  & 0 \\
C_{X \setminus U_1}(X) \ar[r] & C(X) \ar[r] & C_{U_1}(X)  \ar[r] & 0 ,
}
$$
hence the morphism $C_{U_2}(X) \to C_{U_1}(X)$ is surjective.

Let $"\lambda" C$ be the flabby pre-sheaf defined by
$$
X \supset U \mapsto \sect (U;"\lambda" C) = C_U(X)
$$
and set $\lambda C=\left("\lambda" C\right)^\dagger$, the sheaf associated to $"\lambda" C$ (recall that the sheafification functor $(\cdot)^\dagger$ is exact and left adjoint to the  functor from sheaves to pre-sheaves). Since the construction of $\lambda C$ is functorial, the assignment
$C \mapsto \lambda C$ defines a functor 
\begin{equation}\label{eq:lambda-pre}
\lambda \colon \catPCoSh(R_X) \to \catMod(R_X),
\end{equation}
where $\catPCoSh(R_X)$ denotes the category of pre-cosheaves of 
$R$-modules on $X$. Moreover, when restricting to $\catCoSh(R_X)$, we get the desired functor of stacks~\eqref{eq:lambda}.

\begin{example}\label{ex:lambdaDelta}
Consider the pre-cosheaf $R[\delta_x]$ defined by
$$
X\supset U \mapsto R[\{x\}\cap U] = 
     \begin{cases}
     R & \mbox{ if } x\in U\\
     0 & \mbox{ otherwise}
     \end{cases}
$$
where we denote by $R[S]$ the free $R$-module generated by the set $S$.
This is a cosheaf (see Remark~\ref{rk:for} and Example~\ref{ex:dual}), and
$\lambda (R[\delta_x])$ is the skyscraper sheaf with stalk $R$ at $x$. Note that $R[\delta_x]$ is flabby and the sheaf $\lambda (R[\delta_x])$ is $c$-soft. This is in fact a general fact on locally compact spaces.
\end{example}

For the rest of this Section, the topological space $X$ is assumed locally compact\footnote{We use the convention, as in~\cite{KS90}, that a locally compact space is also Hausdorff.}.

Let $C$ be a pre-cosheaf and $S \subset X$ a closed subset. For any compact subset 
$K \subset X$, there is a morphism $C_{K \cap S}(X) \to C_S(X)$, hence we get a morphism
$$
\ilim[K \underset{\text{compact}}{\subset} X ]C_{K \cap S}(X) \to C_S(X).
$$
If $C$ is flabby, this means that $\Union_{K \underset{\text{compact}}{\subset} X}C_{K \cap S}(X) \subset C_S(X)$ as submodules of $C(X)$.

\begin{lemma}\label{le:flabby-cosh} 
Let $C$ be a flabby cosheaf. The following equalities between submodules of $C(X)$ hold true:
\begin{itemize}
\item[(i)] for any finite family $\{U_i\}_{i=1,\dots,n}$ of open subsets of $X$,

$$C(\cap_{i=1,\dots,n}U_i) = \cap_{i=1,\dots,n}C(U_i);$$
\item[(ii)] for any closed subset $S \subset X$,
$$\Union_{K \underset{\text{compact}}{\subset} X}C_{K \cap S}(X) = C_S(X);$$
\item[(iii)] for any family $\{S_i\}_{i \in I}$ of closed subsets of $X$,
$$C_{\cap_{i \in I}S_i}(X) = \cap_{i \in I}C_{S_i}(X).$$
\end{itemize}
\end{lemma}

\begin{proof}
(i) Assume $n=2$. By the Mayer-Vietoris exact sequence~\eqref{eq:MV-cosheaf}, we get $C(U_1 \cap U_2) = C(U_1) \cap C(U_2)$. One then argues by induction.

\smallskip

\noindent
(ii) It remains to prove the inclusion $"\supset"$, {\emph i.e.} given $s \in C_S(X)$, there exists a compact subset $K \subset X$ such that $s \in C_{K \cap S}(X)$.
Let $\{U_i\}_{i\in I}$ be an open cover of $X$ with $U_i \Subset X$ for any $i\in I$. Since $C$ is a cosheaf, we may find $s_{i_\alpha} \in C(U_{i_\alpha})$, $\alpha=1\dots,m$, such that $s = \Sigma_{\alpha=1,\dots, m} e_{U_{i_\alpha}, X}(s_{i_\alpha})$.
Set $U=\union_{\alpha=1,\dots, m} U_{i_\alpha}$ and $K=\overline{U}$. As $C$ is flabby, by identifying $C(U)$
with a submodule of $C(X)$, we get $s \in C(U)$. Since $K \cap S$ is compact, for each open neighborhood $W$ of $K \cap S$ there exist an open neighborhood $W_K$ of $K$ and an open neighborhood $W_S$ of $S$ such that $W_K \cap W_S \subset W$. Then $s \in C_S(X)\cap C(U)\subset C(W_S) \cap C(W_K) = C(W_S \cap W_K) \subset C(W)$, hence $s$ belongs to $\cap_{W \supset K \cap S}C(W)=C_{K \cap S}(X)$.

\smallskip

\noindent
(iii) Given a family $\{S_i\}_{i \in I}$ of closed subsets of $X$, set $S=\cap_{i \in I}S_i$. Then $C_{S}(X) \subset C_{S_i}(X)$ for any $i\in I$, hence $C_S(X) \subset \cap_{i \in I}C_{S_i}(X)$.

\noindent
To prove the inclusion $"\supset"$, assume first that $S_i$ is compact for any $i\in I$. As $X$ is Hausdorff, $S$ is closed, hence compact. For each open neighborhood $W$ of $S$ there exists a finite subset $J\subset I$ such that
$\cap_{i\in J}S_i \subset W$, hence for each $i\in J$ we may find an open neighborhood $W_i$ of $S_i$ such that $\cap_{i\in J}W_i \subset W$. By (i), we get $\cap_{i\in J}C(W_i) = C(\cap_{i\in J}W_i) \subset C(W)$, hence 
\begin{eqnarray*}
C_S(X) = &\bigcap_{W \supset S}C(W) & \supset \bigcap_{W_i \supset S_i \atop J\subset I \text{ finite}}\bigcap_{i \in J}C(W_i)\\
& & = \bigcap_{i \in I}\bigcap_{W_i \supset S_i}C(W_i)=\cap_{i \in I}C_{S_i}(X).
\end{eqnarray*}
\smallskip

\noindent
If the $S_i$'s are not necessarily compact, take $s\in \cap_{i \in I}C_{S_i}(X)$. For any $i\in I$, we have $s\in C_{S_i}(X)=\Union_{K \underset{\text{compact}}{\subset} X}C_{K \cap S_i}(X)$ by (ii), \emph{i.e.} there exists a compact subset $K_i \subset X$ such that $s \in C_{K_i \cap S_i}(X)$. As the $K_i \cap S_i$'s are compact, it follows that $s\in \cap_{i \in I}C_{K_i \cap S_i}(X) = C_{\cap_{i \in I} K_i \cap S_i}(X)\subset C_S(X)$, hence 
$\cap_{i \in I}C_{S_i}(X)\subset C_S(X)$.
\end{proof}

\begin{proposition}\label{pr:flabby-cosh} 
Let $C$ be a flabby cosheaf. The following hold true:
\begin{itemize}
\item[(i)] the pre-sheaf $"\lambda" C$ is separated (in particular, the natural morphism 
$\phi\colon"\lambda"C \to \lambda C$ is a monomorphism of pre-sheaves); 
\item[(ii)] for open subsets $V \Subset U\subset X$, there are natural isomorphisms
\begin{equation}\label{eq:sections}
\plim[V \Subset U] C_V(X) \isoto \plim[V \Subset U]\sect(V;\lambda C) \isofrom \sect(U; \lambda C);
\end{equation}
\item[(iii)] for a compact subset $K\subset X$, there are natural isomorphisms
\begin{equation}\label{eq:compact-sections}
\ilim[K \subset U \Subset X] C_U(X) \isoto \ilim[K \subset U \Subset X]\sect(U;\lambda C) \isoto \sect(K; \lambda C)
\end{equation}
\end{itemize} 
\end{proposition}
\begin{proof}
(i) Let $\{U_i\}_{i \in I}$ be an open cover of an open subset $U\subset X$. We have to prove that the sequence
$$
0 \to C_U(X) \to \prod_{i \in I}C_{U_i}(X)
$$
is exact.
Set $S_i=X \setminus U_i$ and $S=X \setminus U=\cap_{i \in I}S_i$ and consider the diagram with exact rows and columns
$$
\xymatrix{
& 0 \ar[d] & 0 \ar[d] \\
 0 \ar[r] & C_S(X) \ar[d] \ar[r] & C(X) \ar[r] \ar[d] & C_U(X) \ar[d] \ar[r] & 0 \\
0 \ar[r] & \prod_{i \in I}C_{S_i}(X) \ar[r] & \prod_{i \in I}C(X) \ar[r] & \prod_{i \in I}C_{U_i}(X) \ar[r] & 0.
}$$
By diagram chase, it is enough to prove that the first square
is cartesian,  {\it i.e.} that the natural morphism
$$
C_S(X) \to \prod_{i \in I}C_{S_i}(X) \times_{\prod_{i \in I}C(X)}C(X)
$$
is an isomorphism, which is clear, as $C_S(X) = \cap_{i \in I}C_{S_i}(X)$ by Lemma~\ref{le:flabby-cosh} (iii).

\smallskip

\noindent
(ii) For open subsets $V \Subset U\subset X$, there is a commutative diagram
$$
\xymatrix{
\sect(U;\lambda C) \ar[r]^{\cdot|_V} &\sect(V;\lambda C) \\
\sect(U;"\lambda"C) \ar[r]^{\cdot|_V} \ar@{^{(}->}[u]_{\phi_U} & \sect(V;"\lambda"C) \ar@{^{(}->}[u]_{\phi_V}
}
$$
where the vertical arrows are injective by (i). 

\noindent
Given $s \in \sect(U;\lambda C)$, we will prove that there exists $\gamma(s) \in \sect (V;"\lambda" C) = C_V(X)$ such that $\phi_V(\gamma(s))=s|_V$. As $\phi_V$ is injective, such $\gamma(s)$ is unique, hence we get a map 
$\gamma\colon \sect(U;\lambda C) \to  \sect(V;"\lambda"C)$ making the diagram commutative. 
(Note that, as $"\lambda" C$ is a flabby pre-sheaf, there exists $\widetilde{\gamma}(s)\in \sect (U;"\lambda" C)$ such that $\widetilde{\gamma}(s)|_V=\gamma(s)$, hence 
$\phi_U(\widetilde{\gamma}(s))|_V=s|_V$. However, it does not necessarily imply that 
$\phi_U(\widetilde{\gamma}(s))=s$).

\noindent
By definition of $\lambda C$, there exists an open cover $\{U_i\}_{i\in I}$ of $U$ such that $s$ is defined by a family of elements $\{s_i \in C_{U_i}(X)\}_{i\in I}$ satisfying $s_i=s_j$ in $C_{U_{ij}}(X)$, hence $s_i-s_j \in C_{X \setminus U_{ij}}(X)$. 

\noindent
Since $V \Subset U$, we have $V \subset \union_{\alpha=1,\dots,n} U_{i_\alpha}$ for finitely many 
$\{U_{i_1},\cdots,U_{i_n}\}$ and we may find an open cover $\{V_1,\dots,V_n\}$ of $V$ with $\overline{V}_\alpha \subset U_{i_\alpha}$ for each $\alpha=1,\dots,n$. Then it is enough to find $\gamma(s) \in C_V(X)$ such that 
$\phi(\gamma(s))|_{V_\alpha}=s_{i_\alpha}|_{V_\alpha}$ for each $\alpha=1,\dots,n$. By induction, we can easily reduce to the case $n=2$.
Let us consider $s_1,s_2$ such that $s_1-s_2 \in C_{X \setminus U_{12}}(X)$. Then $s_1-s_2 \in C((X \setminus \overline{V_1}) \cup (X \setminus \overline{V_2}))$ as $C$ is flabby. Since $C$ is a cosheaf, we can find $t_i \in  C({X \setminus \overline{V_i}})$ for each $i=1,2$, with $s_1-s_2=t_1-t_2$. Note that, if $W_i\subset X$ is an open subset such that 
$X \setminus V_i \subset W_i$, then $t_i \in C(W_i)$, so that $t_i \in C_{X \setminus V_i}(X)$, hence $t_i=0$ in $C_{V_i}(X)$. Set $\gamma(s)=s_1-t_1=s_2-t_2 \in C_V(X)$. Then $\phi(\gamma(s))|_{V_i}=s_i|_{V_i}$ for each $i=1,2$.

\noindent
It follows that, for open subsets $W \Subset V\Subset U$ we have a commutative diagram
$$
\xymatrix{
\sect(U;\lambda C) \ar[r]^{\cdot|_V}  \ar[rd]^{\gamma} &\sect(V;\lambda C) \ar[r]^{\cdot|_W}  \ar[rd]^{\gamma} & \sect(W;\lambda C) \\
\sect(U;"\lambda"C) \ar[r]^{\cdot|_V} \ar@{^{(}->}[u]_{\phi_U} & \sect(V;"\lambda"C) \ar@{^{(}->}[u]_{\phi_V} \ar[r]^{\cdot|_W}  & \sect(W;"\lambda"C) \ar@{^{(}->}[u]_{\phi_W} 
}
$$
from which we get that the first morphism in~\eqref{eq:sections} is an isomorphism. 

\smallskip

\noindent
(iii) By the same arguments as in (ii), we get the first isomorphism in~\eqref{eq:compact-sections}, whereas the second one follows by~\cite[Prop. 2.5.1 (ii)]{SS15}.
\end{proof}

\begin{proposition}
Let $C$ be a flabby cosheaf. Then the sheaf $\lambda C$ is $c$-soft\footnote{Recall that a sheaf $F$ is $c$-soft if for any compact subsubset $K\subset X$, the restriction morphism 
$\sect(X;F) \to \sect(K; F)$ is surjective.}.
\end{proposition}

\begin{proof}
Let $K\subset X$ be a compact subset. We have to prove that the restriction morphism 
$\sect(X;\lambda C) \to \sect(K; \lambda C)$ is surjective. 

\noindent
For an open subset $V \Subset X$, the surjective morphism $C(X) \to C_V(X)$ factors through $\displaystyle{\plim[U \Subset X] C_U(X)}$. Hence the morphism
$$
\plim[U \Subset X] C_U(X) \to C_V(X)
$$ 
is surjective as well. Right exactness of inductive limits implies that the morphism
$$
\sect(X;\lambda C) \simeq \plim[U \Subset X] C_U(X) \to  \ilim[K \subset V \Subset X] C_V(X) \simeq \sect(K;\lambda C)
$$ 
is surjective, where the two isomorphisms follow by~\eqref{eq:sections} and~\eqref{eq:compact-sections}. 
\end{proof}

It follows that~\eqref{eq:lambda-pre} restricts to a functor
$$
\lambda \colon \catCoSh_{\mathrm{flabby}}(R_X) \to \catMod_{c-\mathrm{soft}}(R_X),
$$
where the term on the left hand side denotes the full subcategory of 
$\catCoSh(R_X)$ of flabby cosheaves and that on the right hand side the full subcategory of $\catMod(R_X)$ of $c$-soft sheaves. 

Recall (see for example~\cite[Chap. II, Lemma 9.14]{Bre97}) that a sheaf is $c$-soft if it is locally $c$-soft; hence the full sub-pre-stack $\stkMod[{c-\mathrm{soft}}](R_X)$ of $c$-soft sheaves is a stack. In order that $\lambda$ defines a functor of stacks, we need to prove that flabbyness for cosheaves is a local property.

\begin{proposition}\label{prop:flabby}
Let $C$ be a cosheaf. Given an open cover $X= \union_{i\in I} U_i$, if $C|_{U_i}$ is flabby for any $i\in I$, then $C$ is flabby.
\end{proposition}

\begin{proof}
Let $V\subset X$ be an open subset. We have to prove that the extension morphism $e_{V,X}\colon C(V) \to C(X)$ is injective. 

\noindent
For any $i\in I$, the cosheaf $C|_{U_i}$ is flabby, hence the extension morphism $e_{V_i,U_i}\colon C(V_i) \to C(U_i)$ is injective, where we set $V_i=V\cap U_i$.  Taking $\ilim[i \in I]$, we get a commutative diagram
\begin{equation}\label{eq:flabby}
\xymatrix{
     \ilim[i \in I]  C(V_i) \ar[r]^-{\simeq} \ar[d] & C(V)  \ar[d]^-{e_{V,X}} \\
      \ilim[i \in I]  C(U_i)  \ar[r]^-{\simeq} & C(X) }
\end{equation}
where the horizontal arrows are isomorphisms, as $C$ is a cosheaf.

\noindent
We may assume that the open cover $\{U_i\}_{i\in I}$ is stable by finite intersections, hence, as in the proof of Lemma~\ref{le:cosh}, we may decompose the two inductive limits in~\eqref{eq:flabby} into filtrant ones (indexed by open covers stable by finite unions), and finite ones. As filtrant inductive limits are exact, they preserve monomorphisms, hence it is enough to consider finite inductive limits. By induction, we may reduce to $X=U_1 \cup U_2$. It follows that we may unfold diagram~\eqref{eq:flabby} into the following diagram with exact rows and columns
$$
\xymatrix{
& 0 \ar[d] & 0 \ar[d] \\
 0 \ar[r] & C(V_1 \cap V_2) \ar[d] \ar[r] &  C(V_1)\oplus C(V_2)  \ar[r] \ar[d] & C(V)\ar[d]^-{e_{V,X}} \ar[r] & 0 \\
0 \ar[r] &  C(U_1 \cap U_2) \ar[r] & C(U_1)\oplus C(U_2) \ar[r] & C(X) \ar[r] & 0.
}$$
By diagram chase, it is enough to prove that the first square is cartesian, but this follows by an easy computation.
\end{proof}
It follows that the full sub-pre-stack $\stkCoSh_{\mathrm{flabby}}(R_X)$ of flabby cosheaves is a stack, hence~\eqref{eq:lambda} restricts to a functor of stacks
$$
\lambda \colon \stkCoSh_{\mathrm{flabby}}(R_X) \to \stkMod[{c-\mathrm{soft}}](R_X).
$$


\begin{theorem}\label{th:c-soft}
The functor $\lambda$ is an equivalence of stacks.
\end{theorem}

The proof of Theorem~\ref{th:c-soft} will be given in Section~\ref{se:Proof}. Note that the $\infty$-categorical version of this equivalence is Lurie's generalization of Poincar\'e-Verdier duality (see~\cite[§ 5.5.5]{Lur17}).

\begin{remark} Given a flabby cosheaf $C$ and an injective $R$-module $L$, the $L$-dual sheaf 
$\Hom[\catMod (R)](C,L)$ is flabby, hence $c$-soft. It follows that the functor of stacks~\eqref{eq:T-dualR}  restricts to
$$
\Hom[\catMod (R)](\, \cdot\,,L) \colon \stkCoSh_{\mathrm{flabby}}(R_X) \to \catop{\stkMod[{c-\mathrm{soft}}](R_X)}.
$$
\end{remark}

\medskip

We end this Section by showing that, for a flabby cosheaf $C$, the sheaf $\lambda C$ is compatible with Bredon's construction (see~\cite[Chap. V, § 1]{Bre97}). 

\begin{definition}
Let $C$ be a pre-cosheaf. The support of  $s\in C(U)$ is the subset $\supp s \subset U$ defined by: $x\notin \supp s$ if and only if $s \in \im(C(V) \to[e_{V,U}] C (U))$ for an open subset $V \subset U$ with $x\notin V$.
\end{definition}

By definition, if $s \in \im(C(V) \to[e_{V,U}] C (U))$ for an open inclusion $V \subset U$, then $\supp s \subset V$. Conversely (see~\cite[Chap. V, Prop. 1.5]{Bre97}), if $C$ is a flabby cosheaf, then $\supp s$ is compact and $\supp s\subset V$ for an open inclusion $V\subset U$ if and only if $s \in \im(C(V) \to[e_{V,U}] C (U))$. In particular, $\supp s=\emptyset$ if and only if $s=0$.

\medskip

Let $C$ be a pre-cosheaf and $S\subset X$ a closed subset. For an open neighborhood  $U\subset X$ of $S$, consider the natural morphism
$$
e\colon C_S(U) = \plim[U\supset V \supset S]C (V) \to C(U).
$$
If $s \in C(U)$ belongs to the image of $e$, then $s \in \im(C(V) \to[e_{V,U}] C (U))$ for each open neighborhood  $V\subset U$ of $S$, hence $\supp s \subset \bigcap_{S\subset V \subset U} V = S$, as $S$ is closed. It follows that $e$ factors through $\{s\in C(U); \, \supp s\subset S \}$, hence we get a morphism, denoted by the same symbol,
$$
e \colon C_S(U) \to  \{s\in C(U); \, \supp s\subset S \}.
$$

\begin{proposition} Let $C$ be a flabby pre-cosheaf. Then the map $e$ is injective. If moreover $C$ is a  cosheaf,  then $e$ is an isomorphism. 
\end{proposition}

\begin{proof}
If $C$ is flabby, then all extension morphisms are injective, hence so is $e$. 
Assume moreover that $C$ is a cosheaf. Given $s\in C(U)$ with $\supp s \subset S$, for any open subset $V \subset U$ such that $S\subset V$, we have $s \in \im(C(V) \to[e_{V,U}] C (U))$, hence 
$$
s \in \im\left(\plim[U\supset V \supset S]C (V) \to C (U)\right)
$$
It follows that $e$ is an isomorphism.
\end{proof}

Let $C$ be a flabby cosheaf. For any open subset $U\subset X$, we get an isomorphism
\begin{eqnarray*}
C_U(X) & = & \coker \left(C_{X \setminus U} (X) \to C (X) \right) \\
& \simeq & \coker \left( \{s\in C(X); \, \supp s\subset X\setminus U \} \to C (X) \right). 
\end{eqnarray*}
It follows that the pre-sheaf $"\lambda" C$ is isomorphic to Bredon's pre-sheaf associated to $C$.

\section{Proof of Theorem~\ref{th:c-soft}}\label{se:Proof}

This Section is devoted to the proof of Theorem~\ref{th:c-soft}. First we review the basics of the "compactly supported sections" functor $ \sect_c$, then we will show that it defines a quasi-inverse of the functor $\lambda$. Here the topological space $X$ is assumed locally compact and all (pre-)cosheaves and (pre-)sheaves are of $R$-modules.

For a pre-sheaf $F$ on $X$, set
$$
\sect_c(X; F) = \{s\in \sect(X; F); \ \supp s \text{ is compact}\}. 
$$
Note that for any open inclusion $V\subset U$ one has an \emph{extension by zero} morphism
$e_{VU}\colon \csect (V; F) \to \csect (U; F)$ making the following diagram commutative
$$
\xymatrix@C=2em{\csect(U; F)  \ar@{^{(}->}[d] & \csect(V; F) \ar@{^{(}->}[d]\ar[l]^-{e_{VU}} \\
\sect(U; F) \ar[r]^-{\cdot |_{V}} & \sect(V; F).}
$$
Hence the assignment 
$$
X\supset U\mapsto \sect_c F (U) = \csect(U; F)
$$
defines a flabby pre-cosheaf $\csect F$. Note that any morphism of pre-sheaves $f\colon F\to G$ defines a morphism of pre-cosheaves $f\colon \csect F \to \csect G$, hence $\csect$ defines a functor from the category of pre-sheaves of $R$-modules on $X$ to the full subcategory of $\catPCoSh(R_X)$ of flabby pre-cosheaves.

\begin{notation}\label{no:csect} For a sheaf $F$ on $X$ and an open inclusion $i_{U,X}\colon U\subset X$, one sets
$$
F_U=\eim {i_{U,X}}\opb i_{U,X} F
$$
where $\opb {i_{U,X}}$ is the usual restriction functor and $\eim{i_{U,X}}$ its left adjoint (the \emph{extension by zero} functor). If $F=R_X$, the constant sheaf, we use the notation $R_U$ instead of the more cumbersome $R_{XU}$.
Note that $F_U$ is the sheaf associated to the pre-sheaf
$$
X\supset V \mapsto
    \begin{cases}
    F(V)  & \mbox{ if } V\subset U\\
    0    & \mbox{ otherwise }
    \end{cases}
$$ 
and it is $c$-soft if $F$ is $c$-soft (see for example~\cite[Prop. 2.5.7]{KS90}). Moreover, one has $\csect (X; F_U)=\csect (U; F)$.
\end{notation}

\begin{proposition}[{\cite[Chap. V, Prop. 1.6]{Bre97}}]\label{pr:c-soft}
If $F$ is a $c$-soft sheaf, then $\csect F$ is a flabby cosheaf.
\end{proposition}

\begin{proof}
We make use of Lemma~\ref{le:cosh}. 
For (i), take an open cover $\{U_i\}_{i\in I}$ stable by finite unions. Then
\begin{align*}
\ilim[i \in I]  \csect F(U_i) & = \ilim[i \in I] \csect(X; F_{U_i}) \\
& \isoto \csect (X;  \ilim[i \in I]F_{U_i}) \\
& \simeq \csect(X; F_{\union_{i\in I} U_i}) = \csect F(\union_{i\in I} U_i),
\end{align*}
where the first isomorphism holds since the functor $\csect(X,\cdot )$ commutes with small filtrant inductive limits (this is well-known, see for example~\cite{SS15} for a proof).

\noindent
For (ii), we have to prove that for any pair of open subsets $U,V\subset X$, the commutative diagram of modules
$$
\xymatrix{ 
     \csect F(U\cap V)  \ar[r]^-{e_{U\cap V,U}} \ar[d]_-{e_{U\cap V,V}} & 
     \csect F(U) \ar[d]^-{e_{U, U\cup V}} \\
     \csect F(V)  \ar[r]^-{e_{V, U\cup V}} & \csect F(U\cup V)}
$$
is cocartesian, \emph{i.e.}, setting $\epsilon = e_{U,U\cup V}-e_{V, U\cup V}$, that the sequence
$$
\csect (X; F_{U\cap V}) \to \csect(X; F_U)\dsum \csect (X; F_V) \to[\epsilon] \csect (X; F_{U\cup V}) \to 0
$$
is exact. This follows by applying the functor $\csect(X;\cdot )$ to the Mayer-Vietoris exact sequence of $c$-soft sheaves (cf. for example~\cite[Prop. 2.3.6]{KS90})
$$
0 \to F_{U\cap V} \to  F_U \dsum  F_V  \to F_{U\cup V} \to 0
$$
 and using the fact that c-soft sheaves are $\csect(X;\cdot)$-acyclic (cf. for example~\cite[Chap. II, Th. 9.9]{Bre97}).
\end{proof}

\begin{example}\label{ex:cont}
Recall that the sheaf $\shc_X$ of continuous complex-valued functions on $X$ is $c$-soft, hence the pre-cosheaf $\shc_{X,c}=\csect \shc_X$ of compactly supported continuous functions is a flabby cosheaf.
\end{example}

By Proposition~\ref{pr:c-soft} follows that $\csect$ restricts to a functor of stacks
$$
\csect \colon \stkMod[{c-\mathrm{soft}}](R_X) \to  \stkCoSh_{\mathrm{flabby}}(R_X).
$$


\medskip

\begin{proof}[Proof of Theorem~\ref{th:c-soft}] Let us prove that $\csect$ defines a quasi-inverse of 
$\lambda$.

\noindent
Let $F$ be a $c$-soft sheaf. Let $V \Subset U\subset X$ be open subsets. The composition of the morphisms
$$
\plim[W \supset X \setminus U]\sect_c(W;F) \to \sect_c(X;F) \to \sect(V;F)
$$
is zero, hence the last arrow factors through
$$
\coker\left(\plim[W \supset X \setminus U]\sect_c(W;F) \to \sect_c(X;F)\right) = (\sect_cF)_U(X) = \sect(U;"\lambda"\sect_cF).
$$
We get a morphism 
$$
\sect(U;"\lambda"\sect_cF) \to \plim[V \Subset U]\sect(V;F) \simeq \sect(U;F)
$$
which defines a morphism of pre-sheaves $"\lambda"\sect_cF \to F$, hence a morphism of sheaves
$\varphi \colon \lambda\sect_cF \to F$ by adjunction.

\noindent
Let us prove that $\varphi_x\colon(\lambda\sect_cF)_x \to F_x$ is an isomorphism for any $x \in X$.
Let $s \in (\lambda\sect_cF)_x$ and suppose that $\varphi_x(s)=0$. Then $s \in \sect_c(X;F)$ and there is an open neighborhood $U\Subset X$ of $x$ such that $s|_U=0$. Hence $\supp s \subset K \setminus U$ for a compact subset $K\subset X$ and the restriction of $s$ to $V \Subset U$ is zero in 
$\sect(V;"\lambda"\sect_cF)$. Then $s$ is zero in 
$$
\ilim[x \in V \atop V \Subset X]\sect(V;"\lambda"\sect_cF) \isoto \ilim[x \in V \atop V \Subset X]\sect(V;\lambda\sect_cF) = (\lambda\sect_cF)_x,
$$
where the isomorphism follows from~\eqref{eq:sections}. It follows that 
$\varphi_x$ is injective. Let $s \in F_x$. Then $s\in\sect(K;F)$ for some compact subset $X \supset K \ni x$. Since $F$ is c-soft, there exists $\widetilde{s} \in \sect_c(X;F)$ with $\widetilde{s}|_K=s$ and $\supp s \subset V$ for an open neighborhood $V\Subset X$ of $K$. Then $\widetilde{s}$ defines a section of $\sect(V;"\lambda"\sect_cF)$ whose restriction is sent to $s$. Hence $\varphi_x$ is surjective.

\noindent
Conversely, let $C$ be a flabby cosheaf. Let $V \Subset W \Subset U \subset X$ be open subsets. Then $C(V) \simeq C_W(V)$ and the commutative diagram
$$
\xymatrix{
C(V) \ar[d]^{\simeq} \ar@{^{(}->}[r] & C(X) \ar[d] \\
C_W(V) \ar@{^{(}->}[r] & C_W(X)
}
$$
(where the horizontal arrows are injective) implies
$$
C(V) \hookrightarrow C_W(X)= \sect(W;"\lambda" C) \hookrightarrow \sect(W;\lambda C). 
$$ 
Let $K$ be a compact subset of $W$ such that $V$ is relatively compact in its interior. The composition of morphisms
$$
C(V) \simeq C_W(V) \to C_W(X) \stackrel{}{\to} C_{W \setminus K}(X) = \sect(W \setminus K;"\lambda" C)
$$
is zero (since it factors through $C_{W \setminus K}(V)=0$). Similarly, the morphism $C(V) \to \sect(W';"\lambda" C)$ is zero for each $W' \Subset W \setminus K$.
By~\eqref{eq:sections} there is an isomorphism $\plim[W' \Subset W \setminus K]\sect(W';"\lambda" C) \simeq \sect(W \setminus K; \lambda C)$, hence we get a commutative diagram
$$
\xymatrix{
& \sect_K(W;\lambda C) \ar[d] \\
C(V) \ar[dr]^0 \ar[ur] \ar[r] & \sect(W;\lambda C) \ar[d] \\
& \sect(W \setminus K;\lambda C)
}
$$
defining an injective morphism $C(V) \to \sect_c(W; \lambda C)$. Taking inductive limits on $V \Subset U$ and $W \Subset U$, we obtain an injective morphism $C(U) \to \sect_c(U;\lambda C)$. Let us prove that it is surjective. Take $t \in \;\sect_c(U;\lambda C)$. Then by~\eqref{eq:sections}
$$
t \in \plim[V \Subset U]\sect(V;\lambda C) \simeq \plim[V \Subset U]C_V(X).
$$
Let $W \Subset V\subset X$ be open subsets with $\supp t \subset W$. The morphism $C_V(X) \to C_{V \setminus \overline{W}}(X)$ sends $t$ to $0$, this implies that $t$ belongs to $C_{\overline{W}}(X)$ and hence, $C$ being flabby, $t$ belongs to $C(U)$ as well. It follows that there is an isomorphisms of cosheaves $C \isoto \sect_c\lambda C$.
\end{proof}



\section{Cosheaves and right-continuous functors}\label{se:Law}

In this Section we prove an Eilenberg-Watts theorem over a topological space $X$, which identifies $\sha$-valued cosheaves on $X$ (for a cocomplete abelian category $\sha$ such that filtrant inductive limits are exact) with $R$-linear right-continuous functors from $\catMod(R_X)$ to $\sha$. In particular, for $R=k$ a field, flabby cosheaves correspond to exact right-continuous functors.

Let $X$ be a topological space and let $\catSh_X$ denote the (complete and cocomplete) category of sheaves of sets on $X$.
Recall that for any open subset $U\subset X$, the (contravariant) functor $h_U = \Hom[\catOp(X)](\,\cdot \,,U)$ commutes with small inductive limits, hence the Yoneda functor 
$$
h\colon \catOp(X) \to \catPSh_X=\catFun (\catop{\catOp(X)},\Set), \quad U\mapsto h_U
$$
factors through the embedding $\catSh_X\subset \catPSh_X$. 

\begin{proposition}\label{pr:Yoneda-cosh}
The Yoneda functor $h$
is a $\catSh_X$-valued cosheaf on $X$.
\end{proposition}

\begin{proof}
By Lemma~\ref{le:1}, it is enough to prove that for any sheaf of sets $\shf$ on $X$, the 
$\shf$-dual pre-sheaf $\Hom[\catSh_X](h,\shf)$ is a sheaf. But this follows from the isomorphism of pre-sheaves $\Hom[\catSh_X](h,\shf)\simeq \shf$. Indeed, for any open subset $U\subset X$, one has $ \sect(U;\Hom[\catSh_X](h,\shf))=\Hom[\catPSh_X](h_U,\shf)\simeq \shf(U)$ by Yoneda Lemma.
\end{proof}

Let $\shc$ be a cocomplete category. The Yoneda cosheaf $h$ induces a pair of adjoint functors
$$
\xymatrix@C=2em{\catPCoSh(\shc_X) \ar@<.5ex>[r]^-{h^+}   & \catFun(\catSh_X,\shc) 
\ar@<.5ex>[l]^-{\oim h}}
$$
where $\oim h = \cdot \circ h$ and $h^+$ denotes the left Kan extension. 

Since both cosheaves and left adjoint functors commute with small inductive limits, the functors $(h^+, \oim h)$ restrict to adjoint functors
\begin{equation}\label{eq:Law}
\xymatrix@C=2em{\catCoSh(\shc_X) \ar@<.5ex>[r]^-{h^+}   & \catFun^{rc}(\catSh_X, \shc)
\ar@<.5ex>[l]^-{\oim h}}
\end{equation}
where the term on the right hand side denotes the full subcategory of right-continuous  functors, \emph{i.e.} which commute with small inductive limits (these are known as Lawvere's distributions on $X$). 

\begin{example}\label{ex:Law}
If $X$ is locally connected, the Lawvere's distribution associated to the connected  components cosheaf $\#_X$ (see Example~\ref{ex:cosh}) is given by $\shf \mapsto \#(E_\shf)$ for $E_\shf$ the \'etal\'e space of the sheaf  $\shf$ (which, aside, is the left adjoint to the functor  $\Set\to \catSh_X$ which sends a set $S$ to its associated constant sheaf $S_X$).
\end{example}

The following result is well-known (cf.~\cite[Prop. 1.5]{Pit85}; see also~\cite[Prop. 1.4.3]{BF06}).

\begin{theorem}\label{th:Law}
\eqref{eq:Law} is an equivalence of categories.
\end{theorem}

\medskip

Let $R$ be a commutative ring. Recall that the pair of adjoint functors
$$
\xymatrix@C=2em{\Set \ar@<.5ex>[r]^-{R[\cdot]}   &  \catMod (R) 
\ar@<.5ex>[l]^-{for}}
$$
(here $for$ denotes the forgetful functor and $R[\cdot]$ the functor sending a set $S$ to the free $R$-module $R[S]$ generated by $S$) extends to a pair of adjoint functors
$$
\xymatrix@C=2em{\catSh_X \ar@<.5ex>[r]^-{R[\cdot]}   &  \catMod(R_X)
\ar@<.5ex>[l]^-{for}}
$$
where, for a sheaf of sets $\shf$, we denote by $R[\shf]$ the sheaf associated to the pre-sheaf $X\supset U\mapsto R[\shf(U)]$. In particular, for any open inclusion $U\subset X$ there is an isomorphism of sheaves
$$
R[h_U]\simeq R_U
$$
(recall that $h_U$ denotes the sheaf 
$X\supset V\mapsto\Hom[\catOp(X)](V,U)$ and $R_U$ was defined in~Notation~\ref{no:csect}).
By Proposition~\ref{pr:Yoneda-cosh} and Remark~\ref{rk:for} we get that the $\catMod(R_X)$-valued flabby pre-cosheaf
$$
R[h]\colon \catOp(X) \to \catMod(R_X), \quad U\mapsto R_U
$$
is a cosheaf.

\begin{notation}
For a category $\shc$, we denote by $R[\shc]$ the associated $R$-linear\footnote{A category is $R$-linear if its morphisms sets are endowed with a structure of $R$-module such that composition is $R$-bilinear.} category, which has the same objects as $\shc$ and 
$$
\Hom[{R\left[\shc\right]}](P, Q) = R\left[\Hom[\shc](P, Q) \right]
$$ 
for any pair of objects $P,Q$. Note that, for any $R$-linear category $\shd$ there is an equivalence of categories
\begin{equation}\label{eq:adj}
\catFun(\shc,\shd)\approx \catFun[R](R\left[\shc\right],\shd),
\end{equation}
where the term on the right hand side denotes the full subcategory of $R$-linear\footnote{An $R$-linear functor is a functor which is $R$-linear at the level of morphisms; the morphisms of $R$-linear functors are the morphisms of the underlying functors.} functors. 
\end{notation}

Let $\sha$ be a cocomplete $R$-linear category.
It follows from Definition~\ref{def:cosheaf} (ii) and from~\eqref{eq:adj} that there is an equivalence of categories 
\begin{equation}\label{eq:eqR}
\catCoSh(\sha_X)\approx \catFun[R]^{rc}(R\left[\catOp(X)\right],\sha),
\end{equation}
where the term on the right hand side denotes the full subcategory of $R$-linear right-continuous functors. 

Consider the $R$-linear right-continuous functor $R\left[\catOp(X)\right]\to\catMod(R_X)$, still denoted by $R[h]$, associated to the Yoneda cosheaf $R[h]$ through~\eqref{eq:eqR} for $\sha=\catMod(R_X)$.
It induces a pair of $R$-linear adjoint functors
\begin{equation}\label{eq:LawR}
\xymatrix@C=2em{\catCoSh(\sha_X) \ar@<.5ex>[r]^-{R[h]^+}   & \catFun[R]^{rc}(\catMod(R_X),\sha) \ar@<.5ex>[l]^-{\oim {R[h]}},}
\end{equation}
where $\oim {R[h]} = \cdot \circ R[h]$ and $R[h]^+$ is the $R$-linear left Kan extension (see for example~\cite[Chap. X, § 4]{MacLa98}).
Note that, since $R[h]$
is fully faithful, there is a natural isomorphism of functors 
\begin{equation}\label{eq:isoKan}
\oim {R[h]}\circ R[h]^+ \simeq \id.
\end{equation}
(see for example~\cite[Th. 2.3.3]{KS06}).

\begin{notation}
Given a $\sha$-valued cosheaf  $C$, we set
$$\cdot\otimes_R C = R[h]^+(C)\colon \catMod (R_X)\to\sha.$$
For a sheaf $F$ of $R$-modules, $F\otimes_R C\in\Ob{\sha}$ is by definition a representative of the functor 
$A\mapsto\Hom[\catMod (R_X)](F, \Hom[\sha](C,A))$ (recall that 
$\Hom[\sha](C,A)$ denotes the $A$-dual sheaf of $C$). In particular,
the assignment $C\mapsto F\otimes_R C$ defines an $R$-linear functor
$$
F\otimes_R \cdot \colon \catCoSh(\sha_X) \to \sha
$$
which is right exact.
\end{notation}

Note that, by choosing $F=R_U$ for an open subset $U \subset X$, from~\eqref{eq:isoKan} one gets an isomorphism in $\sha$
$$
R_U\otimes_R C  \simeq C(U).
$$

\medskip

For the rest of this Section, $\sha$ will denote a cocomplete $R$-linear abelian\footnote{Recall that an abelian category has a unique structure of $\Z$-linear category (see for example~\cite[Th. 8.2.14]{KS06}) and that is cocomplete if and only if it admits all small direct sums.} category 
such that filtrant inductive limits are exact
(\emph{e.g.} $\sha$ is an $R$-linear Grothendieck category\footnote{Recall that a Grothendieck category is a cocomplete abelian category such that filtrant inductive limits are exact and which admits a generator.}, such as $\catMod (A)$ for an $R$-algebra $A$).

The next result is an Eilenberg-Watts theorem over $X$ (see Remark~\ref{rk:EW} (iii)).
\begin{theorem}\label{th:LawR}
\begin{enumerate}
    \item[(i)] \eqref{eq:LawR} is an equivalence of categories.
    \item[(ii)] If $R=k$ is a field, \eqref{eq:LawR} restricts to an equivalence of categories
$$
\catCoSh_{\mathrm{flabby}}(\sha_X)\approx \catFun[k]^{rc, ex}(\catMod(k_X),\sha),
$$
where the term on the right hand side denotes the full subcategory of exact\footnote{Recall that a functor between cocomplete abelian categories is right-continuous if and only if it is right exact and commutes with all small direct sums, and that any left exact functor between abelian categories is $\Z$-linear (see for example~\cite[Prop. 8.2.15]{KS06}).} functors.
\end{enumerate}
\end{theorem}

\begin{proof} 
(i) 
Thanks to~\eqref{eq:isoKan}, in order to prove that \eqref{eq:LawR} is an equivalence of categories, it is enough to show that the natural morphism of functors $R[h]^+ \circ \oim {R[h]} \to \id$ is an isomorphism, {\it i.e} for each $R$-linear right-continuous functor $\Phi \colon\catMod(R_X)\to\sha$ and each sheaf $F$ the morphism $R[h]^+ \circ \oim {R[h]} (\Phi)(F) \to \Phi(F)$ is an isomorphism in $\sha$.

\noindent
Let $F \in \catMod(R_X)$. Recall that there exists an open cover $\{U_i\}_{i \in I}$ of $X$ and an epimorphism 
$\psi\colon R_{(I)} \to F$, where we set $R_{(I)}=\oplus_{i \in I}R_{U_i}$. Replacing $F$ with $\ker \psi$, we find an epimorphism $R_{(J)} \to \ker \psi$ for an open cover $\{U_j\}_{j \in J}$  of $X$, hence there is an exact sequence
$$
R_{(J)} \to R_{(I)} \to F \to 0.
$$


\noindent
Let $\Phi \colon\catMod(R_X)\to\sha$ be an $R$-linear right-continuous functor. Then there is a chain of isomorphisms 
\begin{eqnarray*}
\Phi(F) & \simeq & \Phi(\coker(R_{(J)} \to R_{(I)})) \\
& \simeq & \coker(\Phi(R_{(J)}) \to \Phi(R_{(I)})) \\
& \simeq & \coker\left(\oplus_{j \in J}\Phi(R_{U_j}) \to \oplus_{i \in I}\Phi(R_{U_i}))\right. .
\end{eqnarray*}
Since the functor $R[h]^+ \circ \oim {R[h]} (\Phi)$ is $R$-linear right-continuous as well, in order to prove the isomorphism $R[h]^+ \circ \oim {R[h]} (\Phi)(F) \simeq \Phi(F)$ in $\sha$, we may reduce to $F=R_U$ for an open subset $U\subset X$. In this case we have a chain of isomorphisms
\begin{eqnarray*}
    R[h]^+ \circ \oim {R[h]} (\Phi)(R_U) & \simeq & R_U\otimes_R(\Phi \circ R[h])\\
    & \simeq & \Phi \circ R[h](U) \\
    & \simeq & \Phi(R_U).
\end{eqnarray*}

\medskip

\noindent
(ii)
Assume now that $R=k$, for a field $k$. 

\noindent
Let $\Phi\colon\catMod(k_X)\to\sha$ be a $k$-linear exact right-continuous functor. Since $R[h]$ is flabby and any left exact functor preserves monomorphisms, it follows that the cosheaf $\oim {R[h]}(\Phi)=\Phi \circ R[h]$ is flabby.

\noindent
Conversely, let $C$ be a flabby $\sha$-valued cosheaf.
Then $\cdot\otimes_k C$ is left exact if and only if the sequence in $\sha$
$$
0 \to F\otimes_k C  \to G\otimes_k C 
$$
is exact for any exact sequence of sheaves of $k$-modules 
$$
0 \to F \to G.
$$
Recall that there is an isomorphism $k_U\otimes_k C  \simeq C(U)$ in $\sha$ for each open subset $U \subset X$, hence the sequence 
$$
0 \to k_V\otimes_k C \to k_U\otimes_k C
$$
is exact for each open inclusion $V \subset U$, since $C(V) \to C(U)$ is a monomorphism in the abelian category 
$\sha$.

\noindent
Take an epimorphism $k_{(I)} = \oplus_{i \in I}k_{U_i} \to G$ for some open cover 
$\{U_i\}_{i\in I}$ and set 
$$
F_J=\im (F \oplus k_{(J)} \to G)
$$
for any finite subset $J \subset I$. Hence $G \simeq \ilim[J\subset I  \atop J \text{ finite}]F_J$ and 
$$
G\otimes_k C \simeq \ilim[J\subset I  \atop J \text{ finite}]F_J\otimes_k C,
$$
as $\cdot \otimes_k C$ is right-continuous. It follows that $\cdot \otimes_k C$ is exact if and only if 
$$
0 \to F\otimes_k C \to F_J\otimes_k C
$$
is exact in $\sha$ for any finite subset $J \subset I$. Let $J=\{1,\dots,n\}$ for some $n \in \mathbb{N}$ and set 
\begin{align*}
F_0=&F,\\
F_j=&\im (F \oplus k_{(\{1,\dots,j\})} \to G) \quad j=1,\dots,n.
\end{align*}
Then it is enough to prove that the sequence 
$$0 \to F_{j-1}\otimes_k C \to F_j\otimes_k C$$
is exact in $\sha$ for each $j=1,\dots,n$ . 
Accordingly, we may assume that there exists an epimorphism $k_U \to G$ for an open subset $U\subset X$. 

\noindent
Set $H=\coker (F \to G)$ and $K=\ker(k_U \to H)$. 
Since $k$ is a field, $K\simeq k_V$ for some open subset $V \subset X$ (see~\cite[Exercise II.10]{KS90}), hence we 
get a commutative diagram with exact rows and columns
$$
\xymatrix{
& & 0 \ar[d] & 0 \ar[d] & \\
& & k_V  \ar@{=}[r] \ar[d] & k_V  \ar[d] & \\
0 \ar[r]  & F \ar[r] \ar@{=}[d] & F \oplus k_U \ar[d] \ar[r] & k_U \ar[r] \ar[d] & 0 \\
0 \ar[r] & F \ar[r] & G \ar[r] \ar[d] & H \ar[r] \ar[d] & 0 \\
& & 0 & 0 &
}
$$
By applying the right-continuous functor $\cdot\otimes_k C$, we get a diagram in 
$\sha$ with the second and third columns exact, so that the second row is split exact. By a diagram chase, it follows that the sequence
$$
0 \to F\otimes_k C \to G\otimes_k C \to H\otimes_k C \to 0
$$
is exact in $\sha$.
\end{proof}

\begin{remark}\label{rk:EW}
\begin{itemize}
\item[(i)] Since $\catMod(R_X)$ is a Grothendieck category (see for example~\cite[Th. 18.1.6]{KS06}), it follows that any $R$-linear right-continuous functor 
$\Phi\colon\catMod(R_X)\to\sha$ has a right adjoint 
$\Psi$ (see for example~\cite[Prop. 8.3.27]{KS06}), which is $R$-linear as well, and left-continuous (\emph{i.e.} it commutes with small projective limits). By Theorem~\ref{th:LawR} there is an isomorphism of functors $\Phi \simeq \cdot\otimes_R C$, where $C$ denotes the cosheaf $\oim {R[h]}(\Phi)=\Phi \circ R[h]$. It follows that $\Psi$ is isomorphic to the functor 
$\Hom[\sha](C,\cdot)\colon\sha\to\catMod(R_X)$. In particular, Theorem~\ref{th:LawR} (ii) may be restated as an equivalence of categories
$$
\catCoSh (\sha_X)\approx \catFun[R]^{lc}(\sha,\catMod(R_X))^\op,
$$
where the term on the right hand side denotes the full subcategory of left-continuous functors.

\item[(ii)] Let $\sha=\catMod(R_Y)$ for a topological space $Y$. Then any $R$-linear right-continuous functor $\Phi\colon\catMod(R_X)\to\catMod(R_Y)$ is isomorphic to $\cdot\otimes_R C$, for a $\catMod(R_Y)$-valued cosheaf $C$ on $X$. In particular, if $Y=X$
there are isomorphisms of functors
$$
\id_{\stkMod (R_X)}\simeq \cdot \otimes_R R[h] \ \simeq \Hom[\catMod (R_X)](R[h], \, \cdot\,).
$$
We refer to~\cite{N10} for the study of right-continuous functors between categories of quasi-coherent sheaves on schemes $X$ and $Y$.

\item[(iii)] Let $X=\{pt\}$. Then there are equivalences of categories
$\catMod(R_{\{pt\}}) \\ \approx \catMod (R)$ and 
$\catCoSh(\sha_{\{pt\}})\approx  \sha$, and~\eqref{eq:LawR}
reduces to the equivalence
$$\catFun[R]^{rc}(\catMod (R),\sha)\approx \sha$$
given by $\Phi \mapsto \Phi(R)$. 
In particular, when $\sha=\catMod (A)$ for an $R$-algebra $A$, one gets the classical Eilenberg-Watts theorem. (We refer for example to~\cite{NS16} for the case with $\catMod (R)$ replaced by $\catMod (B)$ for an $R$-algebra $B$ and $\sha$ a cocomplete $R$-linear category). 
Note that, since any cosheaf on $\{pt\}$ is flabby, for $R=k$ a field, one recovers that any $k$-linear right-continuous functor $\catMod (k)\to \sha$ is exact.
\end{itemize}

\end{remark}

\begin{example}\label{ex:LawR}
In the following examples of adjoint functors  associated to a cosheaf, $F$ denotes a sheaf of $R$-modules on $X$ and $L$ an $R$-module.
\begin{itemize}
    \item[(i)] Consider the cosheaf of $R$-modules $R[\delta_x]$ (see Example~\ref{ex:lambdaDelta}).  Then one gets isomorphisms 
    \begin{eqnarray*}
    F\otimes_R R[\delta_x] & \simeq & \opb j_{x} F \quad \text{ in } \catMod (R)\\
    \Hom[\catMod (R)](R[\delta_x], L) & \simeq & \oim{j_{x}} L \quad 
    \text{ in } \catMod (R_X),
    \end{eqnarray*}
    where $j_{x} \colon \{x\} \to X$ is the inclusion, $\opb j_{x}$ and 
    $\oim{j_{x}}$ the sheaf-theoretical inverse and direct image, and we identify 
    $\catMod(R_{\{x\}})$ with $\catMod (R)$. Hence 
    $\cdot\otimes_R R[\delta_x]$ is isomorphic to the "stalk at $x$" functor 
    $$\opb j_{x} \colon \catMod(R_X)\to\catMod (R)$$
    and its right adjoint $\Hom[\catMod (R)](R[\delta_x], \cdot)$ to the "skyscraper at $x$" functor 
    $$\oim {j_{x}} \colon \\ \catMod(R)\to\catMod (R_X).$$ 

    \item[(ii)] Let $X$ be locally path-connected and consider the cosheaf of $R$-modules $H_{0,R_X}$ (see Examples~\ref{ex:cosh} and~\ref{ex:A-dual}). Set 
    $$H_0(X; F) =\ilim[U\in \catOp(X)^\op]F (U)$$
    (the $0$-th singular homology of $X$ with values in $F$). Since the functor $H_0(X;\cdot)$ is $R$-linear right-continuous and $H_0(X;R_U)\simeq R[\pi_{0,X}(U)] = H_0 (U;R)\simeq R_U\otimes_R H_{0,R_X}$ for any open subset $U\subset X$, one gets isomorphisms
    \begin{eqnarray*}
    F\otimes_R H_{0,R_X} & \simeq &  H_0(X;F) \quad \text{ in } \catMod (R)\\
    \Hom[\catMod (R)](H_{0,R_X}, L) & \simeq & \opb a_X L \quad 
    \text{ in } \catMod (R_X),
    \end{eqnarray*}
    where $a_X\colon X \to  \{pt\}$. Then one recovers that the sheaf-theoretical inverse image functor $\opb a_X$ has a left adjoint given by the functor 
    $H_0(X; \cdot)$ (cf.~\cite[Chap. 3]{Bor94}). 
    
    \item[(iii)] Let $X$ be an $n$-dimensional topological manifold and consider the cosheaf of $R$-modules $H_c^n(\ \cdot \ ;R)$ (see Example~\ref{ex:A-dual}). 
    Since the functor $H_c^n(X;\cdot)$ is $R$-linear right-continuous and $H_c^n(X;R_U)\simeq H_c^n(U;R)\simeq R_U\otimes_R H_c^n(\ \cdot \ ;R)$ for any open subset $U\subset X$, one gets isomorphisms
    \begin{eqnarray*}
    F\otimes_R H_c^n(\ \cdot \ ;R) & \simeq &  H_c^n(X;F) \quad \text{ in } \catMod (R)\\
    \Hom[\catMod (R)](H_c^n(\ \cdot \ ;R),L) & \simeq & \opb a_X L \tens_R or_X \quad  \text{ in } \catMod (R_X)
    \end{eqnarray*}
    where $or_X = \Hom[\catMod (R)](H_c^n(\ \cdot \ ;R),R)$ is the orientation sheaf. Then one recovers a classical adjunction given by Poincar\'e duality (cf. ~\cite[Chap. 3]{KS90}), which is isomorphic to the adjunction in (ii) when $X$ is orientable.
\end{itemize}
\end{example}

\medskip

Recall that for an open inclusion $i_{U,V}\colon U\subset V$ there is a pair of adjoint functors 
$$
\xymatrix@C=2em{\catMod(R_U)\ar@<-0.5ex>[r]_-{\epsilon_{UV}}  & \catMod(R_V) 
\ar@<-0.5ex>[l]_-{\rho_{UV}}}
$$
where $\rho_{UV}=\opb {i_{U,V}}$ is the usual restriction functor and $\epsilon_{UV}=\eim{i_{U,V}}$ its left adjoint (the \emph{extension by zero}). 
Note that both functors are right-continuous and $\epsilon_{UV}$ is fully faithful.
These induce a pair of adjoint functors
$$
\xymatrix@C=2em{ \catFun(\catMod (R_U),\sha) \ar@<0.5ex>[r]^-{\oim{\rho_{UV}}}   & \catFun(\catMod (R_V),\sha) \ar@<0.5ex>[l]^-{\oim{\epsilon_{UV}}}}
$$
(here $\oim {\epsilon_{UV}} = \cdot \circ \epsilon_{UV}$ and $\oim {\rho_{UV}} = \cdot \circ \rho_{UV}$), 
which restrict to a pair of adjoint functors
$$
\xymatrix@C=2em{\catFun[R]^{rc}(\catMod(R_U),\sha) \ar@<0.5ex>[r]^-{\oim{\rho_{UV}}}   & \catFun[R]^{rc}(\catMod(R_V),\sha)\ar@<0.5ex>[l]^-{\oim{\epsilon_{UV}}}.}
$$

Define the pre-stack $\stkFun[R]^{rc}(\stkMod (R_X),\sha)$ by
$$
X \supset U \mapsto \catFun[R]^{rc}(\catMod (R_U),\sha)
$$ 
where the restriction functors are given by the $\oim {\epsilon_{UV}}$'s. 

\begin{proposition}\label{pr:LawR}
The pre-stack $\stkFun[R]^{rc}(\stkMod (R_X),\sha)$ is equivalent to the stack of 
$\sha$-valued cosheaves $\stkCoSh(\sha_X)$. In particular, it is a cocomplete stack.
\end{proposition}

\begin{proof}
By Theorem~\ref{th:LawR}, it is enough to check that for any open inclusion $U\subset V$, the following diagram quasi-commutes
$$
\xymatrix@C=2em{\catFun[R]^{rc}(\catMod (R_V),\sha)  \ar[r]^-{\oim {R[h]}} \ar[d]^-{\oim{\epsilon_{UV}}}  & \catCoSh(\sha_V) \ar[d]^-{\cdot |_{U}}\\
\catFun[R]^{rc}(\catMod (R_U),\sha) \ar[r]^-{\oim {R[h]} }  & \catCoSh(\sha_U).}
$$
But this follows immediately from the equality $\eim{i_{U,V}}R_W=R_W$ for any open inclusion $W\subset U$.
\end{proof}

In particular, for a field $k$, we get an equivalence of stacks
$$
\stkCoSh_{\mathrm{flabby}}(\sha_X) \approx \stkFun[k]^{rc, ex}(\stkMod (k_X),\sha)
$$
where the term on the right hand side denotes the full sub-stack of exact functors. 

By Theorem~\ref{th:c-soft} we deduce the following
\begin{corollary}\label{cor:dual}
Assume that $X$ is locally compact and $\sha=\catMod (k)$. There is an equivalence of stacks
$$
\stkMod[{c-\mathrm{soft}}](k_X)\approx \stkFun[k]^{rc, ex}(\stkMod (k_X),\catMod (k)), \quad F \mapsto \cdot\otimes_R \sect_c F.
$$
\end{corollary}
We thus realize the stack of $c$-soft sheaves of $k$-modules as a "dual" of the stack $\stkMod (k_X)$ of sheaves of $k$-modules.


\providecommand{\bysame}{\leavevmode\hbox to3em{\hrulefill}\thinspace}

\end{document}